\documentclass{amsart}
\usepackage[utf8]{inputenc}
\usepackage[T1]{fontenc}
\usepackage[english]{babel}
\usepackage{amsmath,amsfonts,amssymb,amsthm,mathtools}

\theoremstyle{definition}

\theoremstyle{plain}
\newtheorem{thm}{Theorem}
\newtheorem{alg}{Algorithm}
\newtheorem{lem}{Lemma}

\newtheorem{prop}{Proposition}
\newtheorem{cor}{Corollary}

\theoremstyle{remark}
\newtheorem*{rem}{Remark}

\DeclareMathOperator{\Spec}{Spec}

\DeclareMathOperator{\Aut}{Aut}
\DeclareMathOperator{\SAut}{SAut}
\DeclareMathOperator{\Susp}{Susp}

\DeclareMathOperator{\KK}{\mathbb{K}}
\DeclareMathOperator{\GG}{\mathbb{G}}

\DeclareMathOperator{\Aa}{\mathbb{A}}
\DeclareMathOperator{\ZZ}{\mathbb{Z}}

\DeclareMathOperator{\Ker}{Ker\,}

\DeclareMathOperator{\LND}{LND}
\DeclareMathOperator{\ML}{ML}

\title[Flexibility of Cylinders]{Flexibility of Cylinders over Trinomial Varieties}
\author{M. Petrov}
\address{HSE University, Faculty of Computer Science, Pokrovsky Boulevard 11, Moscow, 109028,\hbox{~}Russia; 
\newline
and
\newline
Lomonosov Moscow State University, Faculty of Mechanics and Mathematics, Department of Higher Algebra, Leninskie Gory 1, Moscow, 119991, Russia.}
\email{m.v.petrov@hse.ru}
\date{}
\thanks{This article is an output of a research project (HSE-BR-2025-22) implemented as part of the Basic Research Program at HSE University.}

\begin{document}
\begin{abstract}
    We prove that a trinomial variety $Y$ that is not a cylinder is non-rigid if and only if the cylinder $Y\times\Aa^1$ is flexible. Thus the existence of a single nontrivial action of the additive group on $Y$ suffices for the special automorphism group of $Y \times \Aa^1$ to act infinitely transitively on its smooth locus. In particular, for such cylinders, flexibility, generic flexibility and triviality of the Makar--Limanov invariant are equivalent.
\end{abstract}
\maketitle

\section{Introduction}
Let $\KK$ be an algebraically closed field of characteristic zero. A \textit{trinomial variety} is an affine algebraic variety defined by a system of trinomial equations of a prescribed form. For the precise definition see Section~\ref{sec:trinomialvarieties}. In the case of a single equation, we obtain a \textit{trinomial hypersurface}.
The coordinate rings of trinomial varieties are called \textit{trinomial algebras}. Such algebras arise naturally as Cox rings of normal rational varieties admitting a torus action of complexity one \cite{HausenHerppich,HausenWrobel}. Various geometric and algebraic properties of trinomial varieties have been studied in recent years. Divisor class groups of rational trinomial varieties were computed in \cite{Wrobel}. Homogeneous locally nilpotent derivations were studied for trinomial hypersurfaces in \cite{Zaitseva,GaifullinZaitseva} and for more general trinomial varieties in \cite{Rassolov,KrasikovRassolov}.

Let $\GG_a=(\KK,+)$ and let $\Aut(X)$ be the group of regular automorphisms of a variety $X$. The image of $\GG_a$ in $\Aut(X)$ under a nontrivial regular action is called a $\GG_a$-subgroup. These subgroups generate the \textit{special automorphism group} $\SAut(X)$. A point $x\in X$ is called \textit{flexible} if the tangent vectors to $\GG_a$-orbits through $x$ span $T_xX$. A variety $X$ is called \textit{flexible} if every point of its smooth locus $X_{\mathrm{reg}}$ is flexible. 
An affine variety is called \textit{rigid} if it admits no nontrivial regular actions of the additive group $\GG_a$. A rigidity criterion for factorial trinomial hypersurfaces was obtained in \cite{Arzhantsev16}. This result was extended to arbitrary trinomial hypersurfaces and factorial trinomial varieties in \cite{Gaifullin19}. The classification of rigid trinomial varieties was completed in \cite{EvGaSh}.

It was proved in \cite[Theorem~0.1]{AFKKZ13} that, for an irreducible affine variety $X$ of dimension at least $2$, flexibility is equivalent both to transitivity and to infinite transitivity of the action of $\SAut(X)$ on the smooth locus of $X$.
Flexibility of various classes of varieties was studied in \cite{ArZaKu,GaifullinPalPerepechko,GaifullinShafarevich,IsaevSuspensions,MichalekPerepechkoSuess,ShakhmatovTruong,Shafarevich}.

The orbits of the automorphism group of a trinomial hypersurface were studied in \cite{GaifullinShirinkin}. Sufficient conditions for flexibility of trinomial hypersurfaces and, more generally, trinomial varieties were obtained in \cite{Gaifullin19,VilkinIgnatev}.

\textit{The Makar--Limanov invariant} of an affine variety $X$ is the subalgebra
$$
    \ML(X)=\KK[X]^{\SAut(X)}
$$
of regular functions invariant under all regular $\GG_a$-actions on $X$. Clearly, triviality (i.e., $\ML(X) = \KK$) of the Makar--Limanov invariant is a necessary condition for flexibility.

This invariant was introduced by L.~Makar--Limanov in \cite{MakarLimanov96} to distinguish the Koras--Russell cubic threefold
$$
R=\{x+x^2y+z^2+t^3=0\}\subseteq\Aa^4_{\mathbb C}
$$
from the affine space $\Aa^3_{\mathbb C}$. He proved that $\ML(R)=\mathbb C[x]$, whereas $\ML(\Aa^3_{\mathbb C})=\mathbb C$. In particular, the Koras--Russell cubic is not flexible.

It is natural to ask whether the cylinder over a non-flexible affine variety can be flexible. In \cite{DuboulozCylinder}, A.~Dubouloz proved that the cylinder over the Koras--Russell cubic has trivial Makar--Limanov invariant, i.e.,
$$
    \ML(R\times\Aa^1_{\mathbb C})=\mathbb C.
$$
Recently, P.-M.~Poloni obtained a stronger result by proving that this cylinder is flexible \cite{PoloniCylinder}. This result was subsequently generalized by A.~Asok, A.~Dubouloz, M.~Wendt, and T.~Wittich, who proved that the cylinder over the hypersurface
$$
    \{x+x^2y+z^2+t^e=0\}\subseteq\Aa^4
$$
is flexible for every integer $e\geq2$
\cite[Theorem~2.3.7]{AsokDuboulozWendtWittich}.

An affine variety $X$ is called \textit{generically flexible} if $\SAut(X)$ acts on $X$ with an open orbit. Clearly, generic flexibility implies triviality of the Makar--Limanov invariant. However, a generically flexible variety need not be flexible \cite{GaifullinInvariantDivisors}. 
In the present paper, we study flexibility of cylinders over trinomial varieties. We say that $Y$ is not a cylinder if it is not isomorphic to $Z\times\Aa^1$ for any variety $Z$. By definition, every trinomial variety $X$ is isomorphic to the product of an initial trinomial variety $Y$ and an affine space $\Aa^\theta$, where $\theta\geq0$ is the number of free variables. That is, a trinomial variety that is not a cylinder is just an initial variety in this presentation. It was proved in \cite[Theorem~10.1 and Corollary~10.2]{GaifullinPetrov} that a non-rigid initial trinomial variety has a generically flexible cylinder. We strengthen this result by proving the following theorem.

\setcounter{thm}{1}
\begin{thm}\label{varietythm}
    Let $Y$ be a trinomial variety that is not a cylinder and put $X=Y\times\Aa^1$. Then
    $$
        Y\text{ is non-rigid} \iff
        X\text{ is flexible}.
    $$
\end{thm}
\setcounter{thm}{0}

The paper is organized as follows. In Section 2, we recall some basic facts about locally nilpotent derivations and compute the kernels of certain locally nilpotent derivations on cylinders over trinomial hypersurfaces.
In Section 3, we apply the generalized Bhatwadekar technique developed in \cite{GaifullinPetrov} to construct locally nilpotent derivations on these cylinders and prove Theorem \ref{varietythm} for trinomial hypersurfaces.
In Section 4, using the presentation of non-rigid trinomial varieties as successive suspensions and bisuspensions described in \cite[Section~10]{GaifullinPetrov}, we prove Theorem \ref{varietythm} in full generality.

The author is grateful to S. Gaifullin for suggesting the problem and for helpful discussions.

\textbf{Statement on Use of AI.} During the preparation of this manuscript, the author used OpenAI’s GPT-6 Sol for copy-editing and improving the phrasing in Sections 1–3; all mathematical content in those sections, including Theorem \ref{mainthm}, is the author’s original work. The author also used OpenAI’s GPT-6.3 Astra in exploratory chat-based discussions, during which the model suggested a possible generalization of Theorem \ref{mainthm}. The author verified this suggestion and developed it into Theorem \ref{varietythm} in Section 4. The author retains sole responsibility for the correctness and content of the entire manuscript.

\section{Locally Nilpotent Derivations}
Let $B$ be a commutative $\KK$-domain. A $\KK$-linear map $\delta\colon B\to B$ is a derivation if $\delta(ab)=a\delta(b)+\delta(a)b$ for all $a,b\in B$. A derivation $\delta$ is \textit{locally nilpotent} (an LND) if for every $b\in B$ there exists $n\in\ZZ_{\geq 0}$ such that $\delta^n(b)=0$. We denote the set of locally nilpotent derivations of $B$ by $\LND(B)$. For an irreducible affine variety $X$ we write $\LND(X)=\LND(\KK[X])$.

Let $B=\KK[X]$. Each $\delta\in\LND(B)$ defines an action of $\GG_a$ on $B$ and hence on $X$ by
$$
    s\cdot b=\exp(s\delta)(b)=\sum_{i\geq0}\frac{s^i\delta^i(b)}{i!},
    \qquad s\in\KK,\quad b\in B.
$$
Here $\delta^0$ is the identity and the sum is finite for each $b$. If $\delta\ne0$, this action defines an injective homomorphism $\GG_a\hookrightarrow\Aut(X)$. Every regular $\GG_a$-action arises in this way (see, for example, \cite{Freudenburg}).

An element $r\in B$ is a \textit{local slice} for $D\in\LND(B)$ if $D^2(r)=0$ and $D(r)\ne0$. It is a \textit{slice} if $D(r)=1$. Put $A=\Ker D$ and $p=D(r)$. The \textit{Dixmier map} associated with $r$ is the homomorphism
$$
    \pi_{D,r}\colon B\longrightarrow A_p,\qquad
    \pi_{D,r}(b)=\sum_{i\geq0}\frac{(-r)^i}{i!\,p^i}D^i(b).
$$
We write $\pi_r$ when the derivation is clear. For $h\in B$ we write $X_h=\{q\in X\mid h(q)\ne0\}$, so that $\KK[X_h]=B_h$.

\begin{prop}[Local slice theorem {\cite{Freudenburg}}]\label{localsliceprop}
    Let $B$ be a domain, $D\in\LND(B)$ and $A=\Ker D$. If $v\in B$ satisfies $D(v)=h\in A\setminus\{0\}$, then $B_h=A_h[v]$.
\end{prop}
\begin{rem}
    For $B=\KK[X]$, the principal open $X_h$ is isomorphic to $(\Spec A)_h\times\Aa^1$ with cylinder coordinate $v$. An LND $E$ on $A$ satisfying $E(h)=0$ extends to $B_h$ by $E(v)=0$. Since $B$ is finitely generated, $\widetilde E=h^N E$ restricts to an LND on $B$ for $N$ sufficiently large. Following \cite[Section~7]{GaifullinPetrov}, we refer to this construction as \textit{Bhatwadekar's technique}.
    In the present paper, we apply this technique using two local slices $u$ and $v$ of the same derivation $D$. The first one, satisfying $D(u)=p$, is used to compute $\Ker D$, while the second one, satisfying $D(v)=h$, provides the new cylinder coordinate on $X_h$.
\end{rem}

The following algorithm computes the kernel when the sequence of subalgebras stabilizes \cite[Section~1.4]{VandenEssen}, \cite[Section~8.1.1]{Freudenburg}.
\begin{alg}[Kernel algorithm]\label{vandenessen}
    Let $B=\KK[\beta_1,\ldots,\beta_n]$ be a finitely generated domain, let $D\in\LND(B)$ be nonzero, and let $r$ be a local slice with $p=D(r)$. For each $i$ choose $e_i\geq0$ such that $\alpha_i=p^{e_i}\pi_r(\beta_i)\in B$, and put
    $$A_0=\KK[p,\alpha_1,\ldots,\alpha_n]\subseteq\Ker D.$$
    For $j\geq1$, let $A_j$ be the $\KK$-subalgebra of $B$ generated by all $g\in B$ with $pg\in A_{j-1}$. If $A_j=A_{j-1}$, then $A_j=\Ker D$.
\end{alg}

To test whether $A_1=A_0$, it suffices to find the relations among the images of the generators of $A_0$ in $B/pB$. We recall the computation from \cite[Section~1.4 and Appendix~C.2]{VandenEssen} and \cite[Section~8.1.2]{Freudenburg}.
\begin{alg}[First-step relation check]\label{membershipalg}
    Put $\alpha_0=p$. After omitting redundant generators, write $A_0=\KK[\alpha_0,\ldots,\alpha_N]$. Present $B$ as $\KK[t_1,\ldots,t_n]/(H_1,\ldots,H_l)$ and choose polynomials $G_i(t)$ representing $\alpha_i$. For indeterminates $v_0,\ldots,v_N$ form the ideal
    $$
       J=(v_0-G_0(t),\ldots,v_N-G_N(t),H_1(t),\ldots,H_l(t),G_0(t))
       \subseteq\KK[t,v].
    $$
    Eliminate $t_1,\ldots,t_n$ as in \cite[Proposition~C.2.2]{VandenEssen}. The resulting ideal
    $$
       J\cap\KK[v]=\Ker\bigl(\KK[v]\longrightarrow B/pB,\quad
          v_i\longmapsto\alpha_i\bmod pB\bigr)
    $$
    is the ideal of relations modulo $p$. If $R_1,\ldots,R_s$ generate this ideal, then $A_1=A_0$ if and only if $R_i(\alpha_0,\ldots,\alpha_N)/p\in A_0$ for every $i$. Membership in $A_0$ can be checked by \cite[Proposition~C.2.3]{VandenEssen}.
\end{alg}
In each of the three kernel calculations below we determine this ideal directly. We show that $A_0/pA_0\to B/pB$ is injective and write out the divided relations.

\subsection*{Trinomial hypersurfaces}
We recall the criterion of \cite[Theorem~2]{Gaifullin19} for a trinomial hypersurface $Y$ that is not a cylinder to be rigid. Put
$$
    T_i^{l_i}=\prod_{j=1}^{n_i}T_{ij}^{l_{ij}},\qquad
    l_i=(l_{i1},\ldots,l_{in_i}),\qquad i=0,1,2.
$$
The exponents are positive integers and the three blocks of variables are disjoint. After rescaling and permuting the variables, write the equation of $Y$ as $T_0^{l_0}-T_1^{l_1}-T_2^{l_2}=0$. If a monomial is constant, we place it last and take $n_2=0$.
\begin{prop}[{\cite[Theorem~2]{Gaifullin19}}]\label{rigidity}
    The hypersurface $Y$ is non-rigid if and only if at least one of the following conditions holds.
    \begin{enumerate}
        \item Some $l_{ij}$ equals $1$.
        \item All three monomials are nonconstant. Two of them have only even exponents, with at least one exponent equal to $2$ in each.
    \end{enumerate}
\end{prop}

Write $x_i=T_{0i}$, $y_j=T_{1j}$, $z_k=T_{2k}$ and $(m,n,d)=(n_0,n_1,n_2)$. We use the monomials
$$
    P=\prod_{i=2}^{m}x_i^{a_i},\qquad
    Q=\prod_{j=2}^{n}y_j^{b_j},\qquad
    f(z)=\prod_{k=1}^{d}z_k^{c_k},\quad c_k=l_{2k}.
$$
The two cases of Proposition~\ref{rigidity} give the following forms.

\smallskip
\noindent\textit{Type A.} Choose $l_{01}=1$ and put $a_i=l_{0i}$, $b_j=l_{1j}$. Then
$$
    Y=\{x_1P=g(y)+h\},\qquad g(y)=y_1^{b_1}Q,\qquad h=f(z).
$$
Here $h=1$ if $d=0$. We may assume that all $b_j,c_k>1$, since otherwise $Y$ is flexible by \cite[Theorem~4]{Gaifullin19} and so is $X$.

\smallskip
\noindent\textit{Type B.} Choose $l_{01}=l_{11}=2$ in the two even blocks and put $a_i=l_{0i}/2$, $b_j=l_{1j}/2$. Thus
$$
    Y=\{(x_1P)^2-(y_1Q)^2=f(z)\},\qquad d\geq1.
$$
We may assume that every $c_k>1$, since otherwise we are in type A.

\subsection*{Notation for the reductions}
Let $u$ be the coordinate on the line factor of $X=Y\times\Aa^1$ and put $B=\KK[X]=\KK[Y][u]$.
Our goal is to apply the Bhatwadekar technique iteratively in order to lower the exponents in $P$ and $Q$ until we obtain more LNDs, which then can be translated to the initial cylinder.
Each step lowers one exponent in $P$ or $Q$ by one. We denote the selected variable by $p$ and require its exponent in that product to exceed $1$. A tilde marks the coordinates and products after one step. Thus $\tilde P=P/p$ in an $x$-step and $\tilde Q=Q/p$ in a $y$-step. All coordinates not explicitly changed are retained. In each kernel computation $\mathbf w$ denotes the tuple of unchanged coordinates other than $p$. We use the same symbols for the generators of $A_0$ and the corresponding indeterminates in a presentation.

Write $g_j=\partial g/\partial y_j$ and $f_k=\partial f/\partial z_k$. In calculations involving only $y_1$ or $z_1$, we regard $g$ or $f$ as a polynomial in that variable, with the other variables fixed. We write $g'=g_1$ and abbreviate $g(\tilde y_1,y_2,\ldots,y_n)$ to $g(\tilde y_1)$. For $d\geq1$ we use the same convention for $f$, so $f'=f_1$.

\subsection*{The kernel in type A}
Let $\delta\in\LND(Y)$ be given by
$$
    \delta(x_1)=g'(y_1),\qquad \delta(y_1)=P.
$$
Here and below all unspecified generators are fixed, and we extend derivations of $\KK[Y]$ to $B$ by fixing $u$. This derivation is triangular in $y_1,x_1$ and annihilates $x_1P-g-h$.

\begin{lem}\label{typeAkernel}
    Let $Y$ be of type A and let $p=x_i$ with $i\geq2$ and $a_i>1$. Put $D=p\partial_u+\delta$. Then $\Ker D$ is the coordinate ring of the hypersurface
    $$
        \tilde x_1\tilde P=g(\tilde y_1)+h,\qquad \tilde P=P/p,
    $$
    with $\tilde x_1=p\pi_u(x_1)$, $\tilde y_1=\pi_u(y_1)$ and the unchanged coordinates.
\end{lem}
\begin{proof}
    Since $\delta(p)=0$, the two summands of $D$ are commuting LNDs, and $D(u)=p$. For $r\geq1$ we have $\delta^r(x_1)=P^{r-1}g^{(r)}(y_1)$ and $\delta^2(y_1)=0$. Hence Algorithm~\ref{vandenessen} gives
    \begin{align*}
        \tilde y_1&=y_1-u\tilde P,\\
        \tilde x_1&=px_1+\sum_{r=1}^{b_1}\frac{(-u)^r}{r!}\tilde P^{r-1}g^{(r)}(y_1).
    \end{align*}
    Applying $\pi_u$ to the equation of $Y$ yields the asserted relation. Thus we have a surjection
    $$
        \frac{\KK[p,\tilde x_1,\tilde y_1,\mathbf w]}
             {(\tilde x_1\tilde P-g(\tilde y_1)-h)}
        \longrightarrow A_0\subseteq\Ker D.
    $$
    Since $\pi_u$ fixes $\Ker D$ pointwise and $\pi_u(B)\subseteq(A_0)_p$, we have $(A_0)_p=(\Ker D)_p$ (see \cite[Section~8.1.1]{Freudenburg}). Hence $A_0$ and $\Ker D$ have the same field of fractions. By \cite[Principle~11(e)]{Freudenburg},
    $$
        \dim A_0=\operatorname{tr.deg}_{\KK}\Ker D=\dim B-1=\dim Y.
    $$
    The source is a domain of dimension $\dim Y$, since its defining polynomial is primitive and linear in $\tilde x_1$. Hence the surjection is an isomorphism.

    As $p\mid\tilde P$, reduction modulo $p$ gives
    $$
        \tilde y_1\equiv y_1,\qquad
        \tilde x_1\equiv-u g'(y_1)\pmod p.
    $$
    We apply Algorithm~\ref{membershipalg}. After setting $p=0$ and identifying $\tilde y_1$ with $y_1$, it remains to eliminate $u$ from
    $$
        I=(g(y_1)+h,\ \tilde x_1+ug'(y_1))
        \subseteq\KK[\mathbf w,y_1,\tilde x_1,u].
    $$
    Put $K=\KK(\mathbf w)$. In the polynomial ring $K[u,y_1,\tilde x_1]$ we have
    $$
        (g(y_1)+h,\tilde x_1+ug'(y_1)) =
        \left(
            y_1^{b_1}+\frac{h}{Q},
            u-\frac{y_1\tilde x_1}{b_1h}
        \right),
    $$
since $y_1g'(y_1)=b_1g(y_1)$ and $y_1$ is invertible modulo the first generator.

    The generators on the right-hand side form a Gr\"obner basis for the lexicographic order $u>y_1>\tilde x_1$, since their leading monomials are relatively prime.
    Eliminating $u$ and applying Gauss's lemma, since $\gcd(Q,h)=1$, we obtain that the ideal of relations modulo $p$ is generated by $p$ and $g(\tilde y_1)+h$. Dividing by $p$ gives $1$ and
    $$
        \frac{g(\tilde y_1)+h}{p}=\tilde x_1\frac{\tilde P}{p}\in A_0.
    $$
    Hence $A_1=A_0$ and Algorithm~\ref{vandenessen} yields $\Ker D=A_0$.
\end{proof}

\begin{lem}\label{typeAlocal}
    In the notation of Lemma~\ref{typeAkernel}, the element
    $$
        v=\frac{uh-\tilde x_1\tilde y_1/b_1}{p}
    $$
    belongs to $B$ and satisfies $D(v)=h$.
\end{lem}
\begin{proof}
    Modulo $p$ the numerator equals $u(h+y_1g'(y_1)/b_1)=u(h+g)=0$. Since $\tilde x_1,\tilde y_1,h$ are $D$-invariant and $D(u)=p$, we obtain $D(v)=h$.
\end{proof}

\subsection*{The two kernels in type B}

A trinomial hypersurface of type B admits two natural families of locally nilpotent derivations. Put
$$
    \gamma=x_1P+y_1Q,\qquad
    \rho=x_1P-y_1Q.
$$
Then the defining equation of $Y$ takes the form
$\gamma\rho=f(z)$.

For each $k=1,\ldots,d$, consider the following derivations
of $\KK[Y]$:
$$
\begin{array}{c|ccc}
          & x_1 & y_1 & z_k \\ \hline
 \delta_{+,k} & Qf_k &  Pf_k & 2\rho PQ \\
 \delta_{-,k} & Qf_k & -Pf_k & 2\gamma PQ
\end{array}
$$
All other generators are fixed.

Clearly, $\delta_{+,k}(\rho)=\delta_{-,k}(\gamma)=0$, and both derivations preserve the defining equation of $Y$. Moreover, each of them sends $z_k$ to an invariant and $x_1,y_1$ to polynomials in $z_k$ with invariant coefficients. Hence both derivations are locally nilpotent.

These two families of LNDs arise as a special case of the general construction of locally nilpotent derivations on bisuspensions described in \cite[Section~9]{GaifullinPetrov}, applied to the derivations $\partial_{z_k}$ of $\KK[\Aa^d]$.
In what follows, we put $\delta_\pm=\delta_{\pm,1}$ and write $f(z_1)=z_1^{c_1}W$, where $W=\prod_{k=2}^d z_k^{c_k}$. For a selected variable $p$ we use the notation
$$
    D_\pm=p\partial_u+\delta_\pm,\qquad
    h_+=\rho^2Q,\qquad h_-=\gamma^2P.
$$
Each $D_\pm$ is a sum of commuting LNDs and $D_\pm(u)=p$. In the $x$-reduction we use $D_+$ and in the $y$-reduction we use $D_-$. In each calculation $\pi_u$ is the Dixmier map for the indicated derivation.

\begin{lem}\label{typeBxkernel}
    Let $Y$ be of type B and let $p=x_i$ with $i\geq2$ and $a_i>1$. Then $\Ker D_+$ is the coordinate ring of the hypersurface
    $$
        (\tilde x_1\tilde P)^2-(\tilde y_1Q)^2=f(\tilde z_1),\qquad \tilde P=P/p,
    $$
    with $\tilde x_1=p\pi_u(x_1)$, $\tilde y_1=\pi_u(y_1)$, $\tilde z_1=\pi_u(z_1)$ and the unchanged coordinates.
\end{lem}

\begin{proof}
    Put $\kappa=2\rho\tilde P Q$. Then $\delta_+(z_1)=p\kappa$ and $\delta_+(\kappa)=0$, since $\delta_+$ fixes $\rho,\tilde P,Q$. Induction gives
    $$
        \delta_+^r(x_1)=Q(p\kappa)^{r-1}f^{(r)}(z_1),\qquad
        \delta_+^r(y_1)=P(p\kappa)^{r-1}f^{(r)}(z_1)
    $$
    for $r\geq1$. Since $\delta_+^2(z_1)=0$, Algorithm~\ref{vandenessen} gives
    \begin{align*}
        \tilde z_1&=z_1-u\kappa,\\
        \tilde x_1&=px_1+Q\sum_{r=1}^{c_1}\frac{(-u)^r}{r!}\kappa^{r-1}f^{(r)}(z_1),\\
        \tilde y_1&=y_1+\tilde P\sum_{r=1}^{c_1}\frac{(-u)^r}{r!}\kappa^{r-1}f^{(r)}(z_1).
    \end{align*}
    Applying $\pi_u$ to the equation of $Y$ gives a surjection
    $$
        \frac{\KK[p,\tilde x_1,\tilde y_1,\tilde z_1,\mathbf w]}
             {((\tilde x_1\tilde P)^2-(\tilde y_1Q)^2-f(\tilde z_1))}
        \longrightarrow A_0\subseteq\Ker D_+.
    $$
    As in the proof of Lemma~\ref{typeAkernel}, $(A_0)_p=(\Ker D_+)_p$ implies $\dim A_0=\dim Y$. The source is again the coordinate ring of a type B hypersurface, with $P$ replaced by $\tilde P$. It is therefore a domain of dimension $\dim Y$, so the surjection is an isomorphism.

    Since $p$ divides both $\tilde P$ and $\kappa$, we have
    $$
        \tilde x_1\equiv-uQ f'(z_1),\qquad
        \tilde y_1\equiv y_1,\qquad \tilde z_1\equiv z_1\pmod p.
    $$
    In Algorithm~\ref{membershipalg} it remains to eliminate $u$ from
    $$
        I=((y_1Q)^2+f(z_1),\ \tilde x_1+uQf'(z_1))
        \subseteq\KK[y_1,\mathbf w,z_1,\tilde x_1,u].
    $$
    Put $K=\KK(y_1,\mathbf w)$. In the polynomial ring
    $K[u,z_1,\tilde x_1]$ we have
    $$
        ((y_1Q)^2+f(z_1),\tilde x_1+uQf'(z_1))
        =
        \left(
            z_1^{c_1}+\frac{(y_1Q)^2}{W},
            u-\frac{z_1\tilde x_1}{c_1y_1^2Q^3}
        \right),
    $$
    since $z_1f'(z_1)=c_1f(z_1)$ and $z_1$ is invertible
    modulo the first generator.
    
    The generators on the right-hand side form a Gr\"obner basis for the lexicographic order $u>z_1>\tilde x_1$, since their leading monomials are relatively prime. Eliminating $u$ and applying Gauss's lemma, since $\gcd(W,(y_1Q)^2)=1$, we obtain that the ideal of relations modulo $p$ is generated by $p$ and $(\tilde y_1Q)^2+f(\tilde z_1)$. Dividing by $p$ gives $1$ and
    $$
        \frac{(\tilde y_1Q)^2+f(\tilde z_1)}{p} =\tilde x_1^2\tilde P\frac{\tilde P}{p}\in A_0.
    $$
    Hence $A_1=A_0$ and Algorithm~\ref{vandenessen} gives $\Ker D_+=A_0$.
\end{proof}

\begin{rem}
    For the same $p=x_i$, replacing $y_1$ by $-y_1$ interchanges $\delta_+$ and $\delta_-$ by conjugation. Thus the same description of the kernel holds for $D_-$ with its own Dixmier map.
\end{rem}

\begin{lem}\label{typeBxlocal}
    In the notation of Lemma~\ref{typeBxkernel}, the elements
    $$
        v=\frac{uh_+-\tilde x_1\tilde z_1/c_1}{p},
        \qquad w=u\gamma^2\frac{P}{p}
    $$
    are local slices of $D_+$ and $D_-$, respectively, and satisfy
    $$
        D_+(v)=h_+,\qquad D_-(w)=h_-.
    $$
\end{lem}

\begin{proof}
    Using the congruences in Lemma~\ref{typeBxkernel} and $z_1f'(z_1)=c_1f(z_1)$, we get
    $$
        uh_+-\tilde x_1\tilde z_1/c_1
        \equiv uQ(\rho^2+f)
        =2uQ\rho x_1P\equiv0\pmod p.
    $$
    Hence $v\in B$. Applying $D_+$ to the equality
    $$
        pv=uh_+-\frac{\tilde x_1\tilde z_1}{c_1},
    $$
    we obtain
    $$
        pD_+(v)=ph_+.
    $$
    Since $B$ is a domain, we have $D_+(v)=h_+$. The assertions for $w$ follow immediately from
    $p\mid P$ and $D_-(\gamma)=D_-(P/p)=0$.
\end{proof}

\begin{lem}\label{typeBykernel}
    Let $Y$ be of type B and let $p=y_j$ with $j\geq2$ and $b_j>1$. Then $\Ker D_-$ is the coordinate ring of the hypersurface
    $$
        (\tilde x_1P)^2-(\tilde y_1\tilde Q)^2
        =f(\tilde z_1),\qquad \tilde Q=Q/p,
    $$
    with $\tilde x_1=\pi_u(x_1)$, $\tilde y_1=p\pi_u(y_1)$, $\tilde z_1=\pi_u(z_1)$ and the unchanged coordinates.
\end{lem}

\begin{proof}
    Put $\kappa=2\gamma P\tilde Q$.
    Then $\delta_-(z_1)=p\kappa$ and $\delta_-(\kappa)=0$, since $\delta_-$ fixes $\gamma,P,\tilde Q$. Induction gives
    $$
        \delta_-^r(x_1)=Q(p\kappa)^{r-1}f^{(r)}(z_1),
        \qquad
        \delta_-^r(y_1)=-P(p\kappa)^{r-1}f^{(r)}(z_1)
    $$
    for $r\geq1$. Since $\delta_-^2(z_1)=0$, Algorithm~\ref{vandenessen} gives
    \begin{align*}
        \tilde z_1&=z_1-u\kappa,\\
        \tilde x_1&=x_1+\tilde Q\sum_{r=1}^{c_1}
        \frac{(-u)^r}{r!}\kappa^{r-1}f^{(r)}(z_1),\\
        \tilde y_1&=py_1-P\sum_{r=1}^{c_1}
        \frac{(-u)^r}{r!}\kappa^{r-1}f^{(r)}(z_1).
    \end{align*}
    Applying $\pi_u$ to the equation of $Y$ gives a surjection
    $$
        \frac{\KK[p,\tilde x_1,\tilde y_1,\tilde z_1,\mathbf w]}
             {((\tilde x_1P)^2-(\tilde y_1\tilde Q)^2
             -f(\tilde z_1))}
        \longrightarrow A_0\subseteq\Ker D_-.
    $$
    As in the proof of Lemma~\ref{typeAkernel}, $(A_0)_p=(\Ker D_-)_p$ implies $\dim A_0=\dim Y$. The source is again the coordinate ring of a type B hypersurface, with $Q$ replaced by $\tilde Q$. It is therefore a domain of dimension $\dim Y$, so the surjection is an isomorphism.

    Since $p$ divides both $\tilde Q$ and $\kappa$, we have
    $$
        \tilde x_1\equiv x_1,\qquad
        \tilde y_1\equiv uP f'(z_1),\qquad
        \tilde z_1\equiv z_1\pmod p.
    $$
    In Algorithm~\ref{membershipalg} it remains to eliminate $u$ from
    $$
        I=((x_1P)^2-f(z_1),\ \tilde y_1-uPf'(z_1))
        \subseteq\KK[x_1,\mathbf w,z_1,\tilde y_1,u].
    $$
    Put $K=\KK(x_1,\mathbf w)$. In the polynomial ring $K[u,z_1,\tilde y_1]$ we have
    $$
        ((x_1P)^2-f(z_1),\tilde y_1-uPf'(z_1))
        =
        \left(
            z_1^{c_1}-\frac{(x_1P)^2}{W},
            u-\frac{z_1\tilde y_1}{c_1x_1^2P^3}
        \right),
    $$
    since $z_1f'(z_1)=c_1f(z_1)$ and $z_1$ is invertible modulo the first generator.

    The generators on the right-hand side form a Gr\"obner basis for the lexicographic order $u>z_1>\tilde y_1$, since their leading monomials are relatively prime. Eliminating $u$ and applying Gauss's lemma, since $\gcd(W,(x_1P)^2)=1$, we obtain that the ideal of relations modulo $p$ is generated by $p$ and $(\tilde x_1P)^2-f(\tilde z_1)$. Dividing by $p$ gives $1$ and
    $$
        \frac{(\tilde x_1P)^2-f(\tilde z_1)}{p}
        =\tilde y_1^2\tilde Q\frac{\tilde Q}{p}\in A_0.
    $$
    Hence $A_1=A_0$ and Algorithm~\ref{vandenessen} gives $\Ker D_-=A_0$.
\end{proof}

\begin{lem}\label{typeBylocal}
    In the notation of Lemma~\ref{typeBykernel}, the elements
    $$
        v=\frac{uh_--\tilde y_1\tilde z_1/c_1}{p},
        \qquad w=u\rho^2\frac{Q}{p}
    $$
    are local slices of $D_-$ and $D_+$, respectively, and satisfy
    $$
        D_-(v)=h_-,\qquad D_+(w)=h_+.
    $$
\end{lem}

\begin{proof}
    Using the congruences in Lemma~\ref{typeBykernel} and $z_1f'(z_1)=c_1f(z_1)$, we get
    $$
        uh_--\tilde y_1\tilde z_1/c_1
        \equiv uP(\gamma^2-f)
        =2uP\gamma y_1Q\equiv0\pmod p.
    $$
    Hence $v\in B$. Applying $D_-$ to the equality
    $$
        pv=uh_--\frac{\tilde y_1\tilde z_1}{c_1},
    $$
    we obtain
    $$
        pD_-(v)=ph_-.
    $$
    Since $B$ is a domain, we have $D_-(v)=h_-$. The assertions for $w$ follow immediately from $p\mid Q$ and $D_+(\rho)=D_+(Q/p)=0$.
\end{proof}

\section{Cylinders over Trinomial Hypersurfaces}
In order to prove that a variety $X$ is flexible, it suffices to find an open subset of $X$ consisting of flexible points and to show that each smooth point can be moved into this subset by an automorphism of $X$. We first give the changes of coordinates used to construct the required LNDs.

We use the iterative form of the Bhatwadekar technique \cite[Sections~7--8]{GaifullinPetrov}. In each step we pass from $B$ to $(\Ker D)[v]$, where $D(v)=h$ and $B_h=(\Ker D)_h[v]$. For the next step we drop the tildes, rename $v$ as $u$ and use the new exponents in $P,Q$.

\begin{lem}\label{typeAsimplified}
    Let $Y$ be of type A. Then $X_h\cong(Z\times\Aa^1)_h$, where
    $$
        Z=\left\{\prod_{i=1}^{m}x_i=g(y)+h\right\}.
    $$
    The isomorphism preserves all $x_i,y_j$ with $i,j\geq2$ and all $z_k$.
\end{lem}
\begin{proof}
    Choose $p=x_i$ with $i\geq2$ and current exponent $a_i>1$. Put $\tilde P=P/p$. Since $g(y_1)=Qy_1^{b_1}$, Lemmas~\ref{typeAkernel} and~\ref{typeAlocal} give
    \begin{equation}\label{stepA}
    \begin{aligned}
        \tilde y_1&=y_1-u\tilde P,\\
        \tilde x_1&=px_1+Q\sum_{r=1}^{b_1}\binom{b_1}{r}y_1^{b_1-r}(-u)^r\tilde P^{r-1},\\
        v&=\frac{uh-\tilde x_1\tilde y_1/b_1}{p}.
    \end{aligned}
    \end{equation}
    They satisfy $\tilde x_1\tilde P=g(\tilde y_1)+h$ and $D(v)=h$. By Proposition~\ref{localsliceprop}, \eqref{stepA} gives an isomorphism of the two cylinders over the principal open subsets defined by $h\ne0$.

    For each $i\geq2$ perform $a_i-1$ steps, using the initial exponents for this count. Each step fixes $h$ and lowers the exponent of $x_i$ by one. The resulting equation is that of $Z$, and the composite gives the required isomorphism.
\end{proof}
\begin{rem}
    If $d=0$, then $h=1$ and $X\cong Z\times\Aa^1$ as in \cite[Example~4.11]{GaifullinPetrov}. If in addition $m\geq2$, all $a_i\geq2$ for $i\geq2$, and all $b_j\geq2$, then \cite[Example~4.20]{GaifullinPetrov} gives $\ML(Y)=\KK[x_2,\ldots,x_m]$ and $\ML(Z)=\KK$. Thus $Y$ and $Z$ are not isomorphic and give counterexamples to the generalized Zariski Cancellation Problem.
\end{rem}

\begin{lem}\label{typeBsimplified}
    Let $Y$ be of type B. Denote by $Z_+$ and $Z_-$ the hypersurfaces obtained by setting all $a_i=1$ and all $b_j=1$, respectively, in the equation of $Y$. 
    There are isomorphisms
    $$
        X_{h_+}\cong(Z_+\times\Aa^1)_{h_+},\qquad
        X_{h_-}\cong(Z_-\times\Aa^1)_{h_-}
    $$
    preserving $x_i,y_j,z_k$ for $i,j,k\geq2$. 
\end{lem}
\begin{proof}
    Write $f(z_1)=z_1^{c_1}W$, where $W=\prod_{k=2}^d z_k^{c_k}$. Both reductions fix $W$.

    \smallskip
    \noindent\textit{Reduction of the $x$-exponents.}
    Choose $p=x_i$ with $i\geq2$ and $a_i>1$. Put $\tilde P=P/p$ and $\kappa=2\rho\tilde P Q$. Lemmas~\ref{typeBxkernel} and~\ref{typeBxlocal} give the coordinates
    \begin{equation}\label{stepplus}
    \begin{aligned}
        \tilde z_1&=z_1-u\kappa,\\
        \tilde x_1&=px_1+QW\sum_{r=1}^{c_1}\binom{c_1}{r}z_1^{c_1-r}(-u)^r\kappa^{r-1},\\
        \tilde y_1&=y_1+\tilde P W\sum_{r=1}^{c_1}\binom{c_1}{r}z_1^{c_1-r}(-u)^r\kappa^{r-1},\\
        v&=\frac{uh_+-\tilde x_1\tilde z_1/c_1}{p}.
    \end{aligned}
    \end{equation}
    We have $D_+(v)=h_+$ and
    $$
        (\tilde x_1\tilde P)^2-(\tilde y_1Q)^2=f(\tilde z_1),\qquad
        \rho=\tilde x_1\tilde P-\tilde y_1Q.
    $$
    In particular, $h_+=\rho^2Q$ has the same expression in the new coordinates. By Proposition~\ref{localsliceprop} the step gives an isomorphism after inverting $h_+$.
    
    Both $\tilde P$ and $\kappa$ are divisible by $p$, and $\rho$ is invertible on $h_+\ne0$. Repeating \eqref{stepplus} until all $a_i=1$ gives the asserted isomorphism over $X_{h_+}$.

    \smallskip
    \noindent\textit{Reduction of the $y$-exponents.}
    Start again with $Y$ and choose $p=y_j$ with $j\geq2$ and $b_j>1$. Put $\tilde Q=Q/p$ and $\kappa=2\gamma P\tilde Q$. By Lemma~\ref{typeBykernel} the new coordinates are
    \begin{equation}\label{stepminus}
    \begin{aligned}
        \tilde z_1&=z_1-u\kappa,\\
        \tilde x_1&=x_1+\tilde Q W\sum_{r=1}^{c_1}\binom{c_1}{r}z_1^{c_1-r}(-u)^r\kappa^{r-1},\\
        \tilde y_1&=py_1-PW\sum_{r=1}^{c_1}\binom{c_1}{r}z_1^{c_1-r}(-u)^r\kappa^{r-1},\\
        v&=\frac{uh_--\tilde y_1\tilde z_1/c_1}{p}.
    \end{aligned}
    \end{equation}
    We have $D_-(v)=h_-$ and
    $$
        (\tilde x_1P)^2-(\tilde y_1\tilde Q)^2=f(\tilde z_1),\qquad
        \gamma=\tilde x_1P+\tilde y_1\tilde Q.
    $$
    Thus $h_-=\gamma^2P$ is preserved and Proposition~\ref{localsliceprop} applies after inverting $h_-$.
    
    Both $\tilde Q$ and $\kappa$ are divisible by $p$, and $\gamma$ is invertible on $h_-\ne0$. Repeating \eqref{stepminus} until all $b_j=1$ gives the asserted isomorphism over $X_{h_-}$.
\end{proof}

\begin{prop}\label{typeAflex}
    If $Y$ is of type A with all $b_j,c_k>1$, then $X$ is flexible.
\end{prop}
\begin{proof}
    Denote the coordinates on $Z$ by $\bar x_i,\bar y_j,z_k$. By Lemma~\ref{typeAsimplified}, $\bar x_i=x_i$ for $i\geq2$ and $\bar y_j=y_j$ for $j\geq2$ on $X_h$. On $Z\times\Aa^1$ put
    $$
        E_{ij}(\bar x_i)=g_j(\bar y),\qquad
        E_{ij}(\bar y_j)=\prod_{r\ne i}\bar x_r
        \qquad(1\leq i\leq m,\ 1\leq j\leq n).
    $$
    Each $E_{ij}$ preserves the equation $\prod_r\bar x_r=g(\bar y)+h$, is triangular in $\bar y_j,\bar x_i$ and fixes $h$. It gives an LND $\widetilde E_{ij}$ on $X$.

    On $X$ itself we have $\delta_j(y_j)=P$ and $\delta_j(x_1)=g_j(y)$. For every $x_i$ occurring with exponent $1$ in $x_1P$, put $C_i=x_1P/x_i$. For each $k$ the formulas
    $$
        \varepsilon_{ik}(z_k)=C_i,\qquad
        \varepsilon_{ik}(x_i)=f_k(z)
    $$
    define a triangular LND of $B$ fixing $C_i$. In particular, $C_1=P$.

    Consider the open subset
    $$
        U_A=\left\{q\in X_h\ \middle|\ P(q)\prod_{j=1}^n\bar y_j(q)\ne0\right\}.
    $$
    It is clearly nonempty. On $U_A$ the partial derivative of $x_1P-g-h$ with respect to $x_1$ is $P\ne0$. Thus the components along $x_2,\ldots,x_m$, all $y_j,z_k$ and $u$ are independent coordinates on the tangent space. For $i\geq2$, $\widetilde E_{i1}$ has a nonzero $x_i$-component because $g_1(\bar y)\ne0$, and fixes every other $x_r$ with $r\geq2$. The derivations $\delta_j,\varepsilon_{1k}$ and $\partial_u$ supply the remaining directions. Hence every point of $U_A$ is flexible.

    Let $q\in X_{\mathrm{reg}}$. Suppose first that $h(q)=0$. Then $dh(q)=0$ since all $c_k>1$. If $x_1P$ is nonzero at $q$, take $i=1$, so $C_i(q)\ne0$. Otherwise $g(q)=0$, and $dg(q)=0$ because all $b_j>1$. Smoothness forces some partial derivative of $x_1P$ to be nonzero at $q$. Thus exactly one $x_i$ vanishes there, its exponent is $1$ and $C_i(q)\ne0$. In either case, for every vanishing $z_k$ the flow of $\varepsilon_{ik}$ translates $z_k$ with nonzero speed while fixing $C_i$ and the other $z$-coordinates. We can therefore move $q$ into $X_h$.

    On $X_h$, if $x_i=0$ for some $i\geq2$, the reduced equation gives $g(\bar y)=-h\ne0$. Hence $g_1(\bar y)\ne0$, and the flow of $\widetilde E_{i1}$ moves $x_i$ off zero while fixing the other $x_r$ with $r\geq2$. Repetition gives $P\ne0$. Now each $\widetilde E_{1j}$ translates $\bar y_j$ with nonzero speed equal to $\prod_{i=2}^{m}x_i$ times a power of $h$. It fixes the other $\bar y$-coordinates and all $x_i$ with $i\geq2$. These flows move the point into $U_A$. Hence $X$ is flexible.
\end{proof}

\begin{prop}\label{typeBflex}
    If $Y$ is of type B with all $c_k>1$, then $X$ is flexible.
\end{prop}
\begin{proof}
    We use the two independent reductions of Lemma~\ref{typeBsimplified}. Write $x_i^\pm,y_j^\pm,z_k^\pm$ for the coordinates on $Z_\pm$, viewed as functions on $X_{h_\pm}$. Thus $x_i^\pm=x_i$, $y_j^\pm=y_j$, $z_k^\pm=z_k$ whenever the corresponding index is at least $2$. Put
    $$
        P_i=\prod_{r\ne i}x_r^+,\qquad
        Q_j=\prod_{r\ne j}y_r^-,\qquad f_k^\pm=f_k(z^\pm).
    $$
    On the respective cylinders the preserved factors are
    $$
        \rho=x_i^+P_i-y_1^+Q,\qquad
        \gamma=x_1^-P+y_j^-Q_j.
    $$

    For $1\leq i\leq m$ and $1\leq k\leq d$ define a derivation on $Z_+\times\Aa^1$ by
    $$
        E^+_{ik}(x_i^+)=Qf_k^+,\qquad
        E^+_{ik}(y_1^+)=P_i f_k^+,\qquad
        E^+_{ik}(z_k^+)=2\rho P_i Q.
    $$
    It fixes $\rho,P_i,Q$ and preserves the equation $(x_i^+P_i)^2-(y_1^+Q)^2=f(z^+)$. It sends $z_k^+$ to an invariant and $x_i^+,y_1^+$ to polynomials in $z_k^+$ with invariant coefficients. Thus it is an LND fixing $h_+$. On $Z_-\times\Aa^1$ define, for $1\leq j\leq n$ and $1\leq k\leq d$,
    $$
        E^-_{jk}(x_1^-)=Q_j f_k^-,\qquad
        E^-_{jk}(y_j^-)=-P f_k^-,\qquad
        E^-_{jk}(z_k^-)=2\gamma P Q_j.
    $$
    The same argument gives an LND fixing $\gamma,P,Q_j$ and hence $h_-$. After multiplying by a sufficiently high power of $h_\pm$, these two families give global LNDs $\widetilde E^+_{ik}$ and $\widetilde E^-_{jk}$ on $X$.

    Let $U$ be the open subset of $X$ on which all the original $x_i,y_j,z_k$ are nonzero. Since $\rho\gamma=f(z)$, we have $U\subseteq X_{h_+}\cap X_{h_-}$. Put
    $$
        U_B=\{q\in U\mid z_1^+(q)z_1^-(q)\ne0\}.
    $$
    The point with $x_1^2=2$ and all other coordinates equal to $1$ belongs to $U$. Since $z_1^+$ and $z_1^-$ are nonzero regular functions on the respective reduced cylinders, irreducibility of $X$ gives $U_B\ne\varnothing$.

    On $U_B$ we have $f_1^\pm\ne0$. Among the coordinates $x_i,y_j$ with indices at least $2$, each $\widetilde E^+_{i1}$ with $i\geq2$ has just one nonzero component, along $x_i$. Similarly, each $\widetilde E^-_{j1}$ with $j\geq2$ has just one such component, along $y_j$.

    The original LNDs $\delta_{\pm,k}$ fix all those coordinates. Their remaining components on $Y$ are
    $$
    \begin{array}{c|ccc}
                  &x_1&y_1&z_k\\ \hline
        \delta_{+,k}&Qf_k&Pf_k&2\rho PQ\\
        \delta_{-,k}&Qf_k&-Pf_k&2\gamma PQ
    \end{array}
    $$
    with every other $z$-component zero. The projections of the $\delta_{+,k}$ to the $z$-coordinates form a basis. For each $q\in U_B$ the tangent vector
    $$
        \gamma(q)\delta_{+,1}|_q-\rho(q)\delta_{-,1}|_q
    $$
    has zero $z$-components and $y_1$-component equal to the value of $(\gamma+\rho)P f_1=2x_1P^2 f_1\ne0$ at $q$. Finally, $\partial_u$ gives the cylinder direction. The partial derivative of $(x_1P)^2-(y_1Q)^2-f$ with respect to $x_1$ is $2x_1P^2\ne0$ on $U_B$. Projection onto the coordinates other than $x_1$ therefore identifies $T_qX$ with $\KK^{m+n+d}$. The values of the displayed LNDs span $T_qX$.

    We next move any $q\in X_{\mathrm{reg}}$ into $U$. The two monomials $x_1P$ and $y_1Q$ cannot both vanish at $q$. Indeed, this would imply $f(q)=0$ and hence $df(q)=0$, since every $c_k>1$. All first derivatives of the defining equation would then vanish.

    Suppose $x_1P=0$ and $y_1Q\ne0$ at $q$. Then $f=-(y_1Q)^2\ne0$, so all $y_j,z_k$ are nonzero and $h_+\ne0$. If some $x_i=0$ with $i\geq2$, the product $\tilde P=P/p$ vanishes at every step of \eqref{stepplus}. Indeed, the factor $x_i$ remains even when $p=x_i$, since the current exponent of $p$ exceeds $1$. Thus $\kappa=2\rho\tilde P Q$ vanishes at each step and $z_1^+=z_1\ne0$ at the point. Now $\widetilde E^+_{i1}(x_i)\ne0$. Its flow moves $x_i$ off zero and fixes all other $x_r$ with $r\geq2$. We can choose the parameter to keep the $y_j,z_k$ nonzero, since only finitely many values are excluded. Repeating this gives $P\ne0$. If $x_1$ is still zero, use $\delta_{+,1}(x_1)=Q f_1\ne0$ and again preserve the nonzero coordinates. The case $y_1Q=0$, $x_1P\ne0$ follows in the same way using \eqref{stepminus}, $\widetilde E^-_{j1}$ and $\delta_{-,1}(y_1)=-P f_1$.

    If both monomials are nonzero and $f=0$, exactly one of $\rho,\gamma$ vanishes. When $\rho\ne0$, each $\delta_{+,k}$ translates $z_k$ with nonzero invariant speed $2\rho PQ$. When $\gamma\ne0$, use $\delta_{-,k}$ instead. Successive flows make all $z_k$ nonzero while preserving the nonvanishing of the $x_i,y_j$. This brings the point into $U$.

    On $U$ we have $P,Q,\rho,\gamma,P_1,Q_1\ne0$. The flow of $\widetilde E^+_{11}$ translates $z_1^+$ with speed $2\rho P_1Q$ times a power of $h_+$. We can make $z_1^+\ne0$ while remaining in $U$. Then $\widetilde E^-_{11}$ translates $z_1^-$ with speed $2\gamma P Q_1$ times a power of $h_-$. A general parameter preserves membership in $U$ and the condition $z_1^+\ne0$. The point now lies in $U_B$, proving flexibility of $X$.
\end{proof}

We are now ready to prove the main result of this section.
\begin{thm}\label{mainthm}
    Let $Y$ be a trinomial hypersurface that is not a cylinder and put $X=Y\times\Aa^1$. Then
    $$
        Y\text{ is non-rigid} \iff X\text{ is flexible}.
    $$
\end{thm}
\setcounter{thm}{2}

\begin{proof}
    Suppose that $Y$ is non-rigid.

    If at least two monomials contain a variable with exponent $1$, then $Y$ belongs to Gaifullin's class H3 and is flexible by \cite[Theorem~4]{Gaifullin19}. Hence $X=Y\times\Aa^1$ is flexible as well. If exactly one monomial contains a variable with exponent $1$, then $Y$ is of type A and the assertion follows from Proposition~\ref{typeAflex}. Finally, if all exponents are greater than $1$, then by Proposition~\ref{rigidity} the hypersurface $Y$ is of type B. Thus Proposition~\ref{typeBflex} applies.

    Conversely, suppose that $Y$ is rigid. By the Semi-Rigidity Theorem of Makar-Limanov \cite[Theorem~2.24]{Freudenburg}, all nonzero LNDs of $\KK[Y][u]$ have the same kernel. Taking $\partial_u$, we obtain
    $$
        \ML(X)=\KK[Y]\ne\KK.
    $$
    Since every flexible affine variety has trivial Makar-Limanov invariant, $X$ is not flexible.
\end{proof}

\section{Cylinders over Trinomial Varieties}\label{sec:trinomialvarieties}

We recall the construction of trinomial varieties \cite[Construction~1.1]{HausenWrobel}. It involves a choice of coefficient data $A$, a tuple of distinct scalars in Type~I or a two-row matrix with pairwise linearly independent columns in Type~II. 

Let $r\geq1$, $q\in\{0,1\}$ and let $n_q,\ldots,n_r$ be positive integers. For $i=q,\ldots,r$ put
$$
    M_i=T_i^{l_i}=\prod_{j=1}^{n_i}T_{ij}^{l_{ij}},\qquad
    l_i=(l_{i1},\ldots,l_{in_i})\in\ZZ_{>0}^{n_i}.
$$
We call the variables $T_{i1},\ldots,T_{in_i}$ the $i$-th block. The equations defining the initial variety $Y=Y(A)$ in these variables
are of two types.

\smallskip
\noindent\textit{Type I.} Here $q=1$ and $A=(a_1,\ldots,a_r)$, where
$a_1,\ldots,a_r\in\KK$ are pairwise distinct. The equations are
$$
    M_1+a_1=\cdots=M_r+a_r.
$$

\noindent\textit{Type II.} Here $q=0$ and $A=(a_{ki})$ is a $2\times(r+1)$ matrix over $\KK$ with pairwise linearly independent columns. The equations are
$$
    \det\begin{pmatrix}
        M_i&M_{i+1}&M_{i+2}\\
        a_{1i}&a_{1,i+1}&a_{1,i+2}\\
        a_{2i}&a_{2,i+1}&a_{2,i+2}
    \end{pmatrix}=0,\qquad 0\leq i\leq r-2.
$$
Equivalently, $(M_0,\ldots,M_r)$ belongs to the row space of $A$. Indeed, the first two entries determine a unique linear combination of the rows of $A$, and the equations determine the remaining entries successively. In particular, any two monomials determine all the others. In both types we may permute the blocks together with the corresponding entries or columns of $A$. By \cite[Theorem~1.2(i)]{HausenWrobel}, $Y$ is an irreducible normal complete intersection of codimension $r-1$.

Adjoining $\theta\geq0$ free variables $S_1,\ldots,S_\theta$ gives the trinomial variety $X(A)=Y(A)\times\Aa^\theta$. When we say that a trinomial variety is not a cylinder, we mean precisely $\theta = 0$. As before, we write $X=Y\times\Aa^1$ and denote the coordinate on $\Aa^1$ by $u$.

\setcounter{thm}{1}
\begin{thm}
    Let $Y=Y(A)$ be an initial trinomial variety and put $X=Y\times\Aa^1$. Then
    $$
        Y\text{ is non-rigid}\iff X\text{ is flexible}.
    $$
\end{thm}

We use the rigidity criterion of \cite[Theorems~1 and~3]{EvGaSh}. Put
$$
    J=\{i\in\{q,\ldots,r\}\mid l_{ij}>1\text{ for all }j=1,\ldots,n_i\}.
$$
For Type~I, $Y$ is non-rigid if and only if $|J|\leq1$. For Type~II, $Y$ is non-rigid if and only if one of the following conditions holds.
\begin{enumerate}
    \item $|J|\leq2$.
    \item $|J|=3$ and two of the blocks indexed by $J$ have only even exponents, with at least one exponent equal to $2$ in each.
\end{enumerate}

Recall that an \textit{$m$-suspension} over an affine variety $V$ is a subvariety of $V\times\Aa^m$ of the form
$$
    \Susp(V,f,k_1,\ldots,k_m)
    =\{ y_1^{k_1}\cdots y_m^{k_m}= f\},
$$
where $f\in\KK[V]$ is a nonzero noninvertible regular function and $k_1,\ldots,k_m$ are positive integers. For $m=2$ and $k_1=k_2=1$ we obtain the usual suspension. In the proof below we use $m$-suspensions with $k_1=1$.

\begin{proof}[Proof of Theorem~\ref{varietythm}]
    If $Y$ is rigid, then $\ML(X)=\KK[Y]\ne\KK$ by \cite[Theorem~2.24]{Freudenburg}, as in the proof of Theorem~\ref{mainthm}. Hence $X$ is not flexible.

    Suppose that $Y$ is non-rigid. We prove that $\SAut(X)$ acts transitively on $X_{\mathrm{reg}}$ by induction on $r$. This suffices by \cite[Theorem~0.1]{AFKKZ13}, since $\dim X\geq2$.

    \smallskip
    \noindent\textit{The base cases.}
    If $r=1$, $Y$ is an affine space, which is indeed flexible. If $r=2$, $Y$ is a trinomial hypersurface, and Theorem \ref{mainthm} applies.

    \smallskip
    \noindent\textit{Lifting actions from a smaller cylinder.} Let $r\geq3$. We use induction to move within the fibres of a projection and then construct actions to move between them.

    The rigidity criterion gives at least one $i\notin J$. For any such $i$, renumber the variables so that $l_{i1}=1$ and put
    $$
        \widehat T_i=(T_{i2},\ldots,T_{in_i}),\qquad
        L_i=\prod_{j=2}^{n_i}T_{ij}^{l_{ij}},\qquad M_i=T_{i1}L_i.
    $$
    Let $Y_i$ be the initial variety obtained by deleting the $i$-th block and the corresponding entry or column of $A$. The remaining monomials determine $M_i$ as a regular function $F_i$ on $Y_i$. In Type~I we have $F_i=M_k+a_k-a_i$ for any $k\ne i$.
    In Type~II, $F_i$ is a linear combination of any two remaining monomials. In either case $F_i$ is nonzero and noninvertible. Adjoining the $i$-th block to $Y_i$ gives the $n_i$-suspension
    $$
        Y=\Susp(Y_i,F_i,1,l_{i2},\ldots,l_{in_i})
          =\{T_{i1}L_i=F_i\}\subseteq Y_i\times\Aa^{n_i}.
    $$
    Deleting this block decreases $r$ by one and leaves the blocks indexed by $J$ unchanged. Thus $Y_i$ is non-rigid by the same criterion, and $Y_i\times\Aa^1$ is flexible by induction.

    Eliminating $T_{i1}$ on $X_{L_i}$ gives an isomorphism
    $$
        X_{L_i}\cong (Y_i\times\Aa^1)\times(\KK^\times)^{n_i-1},
    $$
    where the projection $\pi_i$ onto the torus is given by $\widehat T_i$.

    Applying \cite[Lemma~2.23]{GaifullinPetrov} to the suspension over $Y_i\times\Aa^1$, we obtain, for each $E\in\LND(Y_i\times\Aa^1)$, an LND $\widetilde E$ on $X$ given by
    $$
        \widetilde E(b)=L_iE(b)\quad(b\in\KK[Y_i][u]),\qquad
        \widetilde E(T_{i1})=E(F_i),\qquad
        \widetilde E(T_{ij})=0\quad(j\geq2).
    $$
    The lifted actions fix $\widehat T_i$. On each fibre of $\pi_i$ they induce the original actions on the smaller cylinder up to rescaling the parameter by the nonzero value of $L_i$. Hence, by \cite[Theorem~0.1]{AFKKZ13}, the smooth points of each fibre of $\pi_i$ belong to a single $\SAut(X)$-orbit.

    Fix $i\notin J$. It now suffices to move every smooth point of $X$
    into the fibre
    $$
        C_i=\{a\in X\mid \widehat T_i(a)=(1,\ldots,1)\}.
    $$
    If $n_i=1$, then $C_i=X$ and we are done. Otherwise we need actions that move the coordinates of $\widehat T_i$.

    \smallskip
    \noindent\textit{Reaching $C_i$ using a second suspension.} Suppose that there is a second block $j\notin J$, $j\ne i$. After renumbering we may assume that $l_{j1}=1$. We shall change $\widehat T_i$ while keeping $\widehat T_j$ fixed.

    Let $U\subseteq X$ be the open subset where all $T_{kl}$ are nonzero. In Type~I we may choose the common value of $M_k+a_k$ distinct from all $a_k$. In Type~II we may choose a linear combination of the two rows of $A$ with all entries nonzero. We can realize these monomial values independently in the disjoint blocks. Thus $U\ne\varnothing$. Moreover, $U\subseteq X_{\mathrm{reg}}$, since the ambient differentials $dM_k$ are linearly independent there and the $r-1$ relations on the monomials have independent linear parts.

    Let $a\in U$. We shall find a point $b\in C_i\cap U$ belonging to the same fibre of $\pi_j$ as $a$. For this purpose, put
    $$
        T_{i1}(b)=M_i(a),\qquad
        T_{ik}(b)=1,\quad 2\leq k\leq n_i,
    $$
    and leave all other coordinates unchanged. Since $l_{i1}=1$, we have $M_k(a)=M_k(b)$ for every $k$. Hence $b$ satisfies all the defining equations of $X$ and belongs to $C_i\cap U$. Moreover, since $i\ne j$, we have $\pi_j(a)=\pi_j(b)$. By the transitivity of the lifted actions on the smooth locus of each fibre of $\pi_j$, there exists $\varphi\in\SAut(X)$ such that $\varphi(a)=b$.

    It remains to move each smooth point $a$ of $X$ into $U$. If $M_k(a)\ne0$ for some $k\notin J$, then $L_k(a)\ne0$. Hence the fibre of $\pi_k$ through $a$ meets $U$, and therefore the $\SAut(X)$-orbit of $a$ meets $U$ by the above argument.

Suppose now that $M_k(a)=0$ for every $k\notin J$. Since there are at least two such indices, at least two monomials vanish at $a$. This is possible only in Type~II, and then all monomials vanish. By smoothness the Jacobian matrix has rank $r-1$, so some $dM_k$ is nonzero. Hence exactly one variable of the $k$-th block vanishes and its exponent is $1$. Taking this variable as $T_{k1}$, we again obtain $L_k\ne0$. Thus we are in the previous case. The lifts for block $k$ move the point into $U$ and those for block $j$ move it into $C_i$.

    \smallskip
    \noindent\textit{The exceptional four-block case.}
    Suppose that exactly one monomial contains a variable with exponent $1$. In Type~I and in Type~II with $|J|\leq2$ there are at least $r-1\geq2$ such monomials. Thus $Y$ is of Type~II with $|J|=3$. Since there are $r+1$ monomials, we have $(r+1)-3=1$, that is, $r=3$.

    After permuting the blocks we may assume that $J=\{0,1,2\}$. By the rigidity criterion we may choose $M_0$ and $M_1$ so that all their exponents are even and each has an exponent equal to $2$. Renumbering within the blocks, we may assume that $l_{01}=l_{11}=2$ and $l_{31}=1$. The variety $Y$ can be expressed as follows.
    $$
        M_2=\alpha M_0+\beta M_1,\qquad
        M_3=\alpha' M_0+\beta' M_1.
    $$
    Pairwise independence of the columns of $A$ implies that all four coefficients are nonzero and $\alpha\beta'-\alpha'\beta\ne0$.

    Since $l_{01}=l_{11}=2$, we can absorb $\alpha$ and $-\beta$ into the first variables of the corresponding blocks by setting
    $$
        x_1=\sqrt{\alpha}\,T_{01},\qquad
        y_1=\sqrt{-\beta}\,T_{11}.
    $$
    For the remaining variables we use the notation of type B. Put $m=n_0$, $n=n_1$, $d=n_2$ and write $x_i=T_{0i}$ and $y_j=T_{1j}$ for $i,j\geq2$, and $z_k=T_{2k}$ for $1\leq k\leq d$. Put
    $$
        P=\prod_{i=2}^m x_i^{l_{0i}/2},\qquad
        Q=\prod_{j=2}^n y_j^{l_{1j}/2},\qquad
        W=\prod_{k=2}^d z_k^{c_k},
        \qquad c_k=l_{2k}.
    $$
    Then
    $$
        \alpha M_0=(x_1P)^2,\qquad
        -\beta M_1=(y_1Q)^2,\qquad
        M_2=z_1^{c_1}W.
    $$
    Substituting these expressions into the defining equations of $Y$, we obtain
    \begin{equation}\label{fourblocks}
        (x_1P)^2-(y_1Q)^2=z_1^{c_1}W, \qquad
        T_{31}L_3=\lambda(x_1P)^2+\mu(y_1Q)^2,
    \end{equation}
    where $\lambda=\alpha'/\alpha$ and $\mu=-\beta'/\beta$. In particular,
    $$
        \lambda\mu(\lambda+\mu)\ne0.
    $$

    The first equation of \eqref{fourblocks} defines the type B hypersurface $Y_3$ obtained by deleting the last block. Its cylinder is flexible by Proposition~\ref{typeBflex}. The second equation presents $Y$ as an $n_3$-suspension over $Y_3$ with
    $$
        F_3=\lambda(x_1P)^2+\mu(y_1Q)^2.
    $$

    As shown above, the lifts of the LNDs from $Y_3\times\Aa^1$ allow us to move between any two smooth points of the same fibre of $\pi_3$. However, all these lifts fix the coordinates $T_{32},\ldots,T_{3n_3}$. Since there is no second block outside $J$, we shall apply Bhatwadekar's technique to the suspension in \eqref{fourblocks} in order to construct LNDs moving these coordinates.

    \smallskip
    \noindent\textit{Moving smooth points into a principal open
    subset.}
    As in the proof of Proposition~\ref{typeBflex}, put
    $$
        \rho=x_1P-y_1Q,\qquad
        \gamma=x_1P+y_1Q.
    $$
    Then $\rho\gamma=z_1^{c_1}W$. Put
    $$
        h=\rho PQW\in\KK[Y_3].
    $$
    We regard $h$ as a regular function on $X$ via the natural projection $X\to Y_3$.

    We first show that the $\SAut(X)$-orbit of every smooth point of $X$ meets $X_h$.

    Let $a\in X_{\mathrm{reg}}$. Suppose that $L_3(a)\ne0$. The fibre of $\pi_3$ through $a$ is isomorphic to $Y_3\times\Aa^1$. Under this isomorphism its intersection with $X_h$ corresponds to $(Y_3)_h\times\Aa^1$. Since $h$ is a nonzero regular function on $Y_3$, this is a nonempty open subset and hence contains smooth points. Thus the lifted actions move $a$ into $X_h$.

    Suppose now that $L_3(a)=0$. Then $M_3(a)=0$. If one more monomial vanished at $a$, all four monomials would vanish, since in Type~II any two monomial values determine the others. All exponents in the first three blocks exceed $1$, so in this case
    $$
        dM_0(a)=dM_1(a)=dM_2(a)=0.
    $$
    Hence the Jacobian matrix of the defining equations of $Y$ would have rank at most $1$, contradicting the smoothness of $a$. Therefore
    $$
        M_0(a)M_1(a)M_2(a)\ne0.
    $$
    In particular, $P,Q,W$ are nonzero at $a$, and so is $\rho$, since $\rho\gamma=M_2$. Thus $a\in X_h$.

    \smallskip
    \noindent\textit{An LND on the base of the suspension.}
    Put $R=\KK[(Y_3)_h]$ and write
    $$
        F=F_3=\lambda(x_1P)^2+\mu(y_1Q)^2.
    $$
    Consider the LND $\xi=\delta_{+,1}$ of $\KK[Y_3]$ introduced in Section~2. Recall that
    $$
        \xi(x_1)=c_1z_1^{c_1-1}QW,\qquad
        \xi(y_1)=c_1z_1^{c_1-1}PW,\qquad
        \xi(z_1)=2\rho PQ.
    $$
    All other generators are fixed. In particular, $\xi(\rho)=0$, so $\xi(h)=0$ and $\xi$ extends to an
    LND of $R$.

    We claim that $F$ is nonconstant on every $\GG_a$-orbit in $(Y_3)_h$ corresponding to $\xi$. Indeed, since $\rho PQ$ is a nonzero invariant on this open subset, $z_1$ is a polynomial of degree $1$ in the parameter of the action, i.e., for a fixed point $a \in (Y_3)_h$ we have $z_1(s\cdot a) = z_1(a) + 2s\rho(a)P(a)Q(a)$.
    
    It follows from
    $$
        \gamma=\frac{z_1^{c_1}W}{\rho}
    $$
    that $\gamma$ is a polynomial of degree $c_1$ in the same parameter. Since
    $$
        x_1P=\frac{\gamma+\rho}{2},\qquad
        y_1Q=\frac{\gamma-\rho}{2},
    $$
    the polynomials $x_1P$ and $y_1Q$ have degree $c_1$ and the same leading coefficient. As $\lambda+\mu\ne0$, the restriction of $F$ to every such orbit has degree $2c_1$. In particular, $F$ is a nonzero noninvertible element of $R$.

    We next show that
    $$
        (F,\xi(F))=R.
    $$
    We have
    $$
        \xi(F)=2c_1PQWz_1^{c_1-1}
                    (\lambda x_1P+\mu y_1Q).
    $$
    Suppose that $F$ vanishes at a point of $(Y_3)_h$. Neither $x_1P$ nor $y_1Q$ can vanish at this point, since otherwise both would vanish, contrary to $\rho\ne0$. Moreover, $z_1\ne0$. Indeed, otherwise the first equation of \eqref{fourblocks} would give $(x_1P)^2=(y_1Q)^2$ and hence
    $$
        F=(\lambda+\mu)(x_1P)^2\ne0.
    $$
    Finally, the identity
    $$
        F-y_1Q(\lambda x_1P+\mu y_1Q)
        =\lambda x_1P\rho
    $$
    shows that $\lambda x_1P+\mu y_1Q$ is nonzero at this point. Thus $\xi(F)$ is nonzero wherever $F$ vanishes. The claim follows from the Nullstellensatz.

    \smallskip
    \noindent\textit{Lowering the exponents in $L_3$.}
    We now apply Bhatwadekar's technique to the suspension over $(Y_3)_h$. We shall lower the exponents of $T_{32},\ldots,T_{3n_3}$ one at a time, keeping these coordinates and the function $h$ unchanged.

    Write $t=T_{31}$, $p_j=T_{3j}$ for $j\geq2$ and $\mathbf p=(p_2,\ldots,p_{n_3})$. Then
    $$
        \KK[X_h]=
        \frac{R[\mathbf p,t,u]}{(tL_3-F)},\qquad
        L_3=\prod_{j=2}^{n_3}p_j^{l_{3j}}.
    $$

    Suppose that the current exponent of some $p=p_j$ exceeds $1$ and put $N=L_3/p$. In particular, $p\mid N$. By \cite[Lemma~2.23]{GaifullinPetrov}, the LND $\xi$ lifts to the suspension. Adding $p\partial_u$ to this lift, we obtain the LND $D$ of $\KK[X_h]$ given by
    $$
        D(t)=\xi(F),\qquad
        D(a)=pN\xi(a)\quad(a\in R),\qquad
        D(u)=p,\qquad D(p_k)=0\quad(k\geq2).
    $$

    Since $(F,\xi(F))=R$, we may apply \cite[Proposition~3.12]{GaifullinPetrov}. Namely, writing $\pi_u$ for the Dixmier map corresponding to $D$ and putting
    $$
        \tilde a=\pi_u(a)\quad(a\in R),\qquad
        \tilde t=p\pi_u(t),
    $$
    we obtain
    $$
        \Ker D=
        \frac{\tilde R[\mathbf p,\tilde t]}
             {(\tilde tN-\tilde F)},
        \qquad \tilde R=\pi_u(R)\cong R.
    $$
    Thus the exponent of $p$ in the defining equation of $\Spec\Ker D$ is decreased by one.

    It remains to construct a slice of $D$. Choose $g,q\in R$ such that
    $$
        g\xi(F)+qF=1.
    $$
    By the definition of the Dixmier map,
    $$
        \tilde a=
        \sum_{r\geq0}\frac{(-u)^r}{r!}N^r\xi^r(a),
        \qquad a\in R,
    $$
    and
    $$
        \tilde t=
        pt+\sum_{r\geq1}
        \frac{(-u)^r}{r!}N^{r-1}\xi^r(F).
    $$
    Since $p\mid N$, reduction modulo $p$ gives
    $$
        \tilde g\equiv g,\qquad
        \tilde t\equiv-u\xi(F)\pmod p.
    $$
    Consequently,
    $$
        u+\tilde g\tilde t
        \equiv u(1-g\xi(F))
        =uqF\equiv0\pmod p,
    $$
    where the last congruence follows from $F=tpN$. Hence
    $$
        v=\frac{u+\tilde g\tilde t}{p}
    $$
    belongs to $\KK[X_h]$. Since $\tilde g,\tilde t,p$ are $D$-invariant and $D(u)=p$, we obtain $D(v)=1$.

    By Proposition~\ref{localsliceprop},
    $$
        \KK[X_h]=(\Ker D)[v]
        \cong\frac{R[\mathbf p,\tilde t,v]}
                    {(\tilde tN-F)}.
    $$
    Moreover, $\pi_u$ fixes $h$ and all $p_k$, since these elements belong to $\Ker D$. Thus the isomorphism preserves $h$ and the coordinates $p_2,\ldots,p_{n_3}$.

    As in the reductions in Section~3, we drop the tildes, rename $v$ as $u$ and repeat the construction until all exponents in $L_3$ are equal to $1$. We obtain a presentation
    $$
        \KK[X_h]\cong
        \frac{R[\mathbf p,t,u]}
             {(tp_2\cdots p_{n_3}-F)}
    $$
    in which $h$ and all $p_j$ retain their original values.

    \smallskip
    \noindent\textit{Moving the remaining coordinates to $1$.}
    We shall now use the obtained presentation to move every point of $X_h$ into $C_3$.

    Fix $j\in\{2,\ldots,n_3\}$ and put
    $$
        K_j=t\prod_{\substack{2\leq k\leq n_3\\k\ne j}}p_k.
    $$
    The defining equation of the suspension takes the form
    $$
        p_jK_j=F.
    $$
    Since $p_j$ occurs with exponent $1$, we can apply \cite[Lemma~2.23]{GaifullinPetrov} with $p_j$ as the first coordinate of the suspension. We obtain the LND $E_j$ given by
    $$
        E_j(a)=K_j\xi(a)\quad(a\in R),\qquad
        E_j(p_j)=\xi(F),
    $$
    fixing $t,u$ and all $p_k$ with $k\ne j$.

    Let $a\in X_h$. We show that the $\GG_a$-action corresponding to $E_j$ moves $a$ to a point at which $p_j=1$.

    If $K_j(a)=0$, then $F(a)=0$ and hence $\xi(F)(a)\ne0$. Since $K_j$ is $E_j$-invariant, the action fixes the point of the base $(Y_3)_h$ and translates $p_j$ with nonzero speed $\xi(F)(a)$.

    If $K_j(a)\ne0$, the induced motion on the base is the $\GG_a$-action corresponding to $\xi$ with the parameter multiplied by $K_j(a)$. As shown above, $F$ is a nonconstant polynomial in the parameter of this action. Therefore the same holds for
    $$
        p_j=\frac{F}{K_j(a)}
    $$
    along the orbit of $a$. Since $\KK$ is algebraically closed, this polynomial takes the value $1$.

    Thus in either case we can make $p_j$ equal to $1$ while keeping all other $p_k$ fixed.

    Finally, each $E_j$ fixes $h$. Clearing denominators on a finite set of generators of $\KK[X]$, we obtain an LND $h^NE_j$ of $\KK[X]$ for $N$ sufficiently large. Its orbits on $X_h$ coincide with those of $E_j$, since $h$ is constant and nonzero along each such orbit.

    Applying the corresponding $\GG_a$-actions successively for $j=2,\ldots,n_3$, we move every point of $X_h$ into $C_3$. Recall that the reductions preserve all coordinates $p_j=T_{3j}$, so this is precisely the fibre $C_3$ chosen in the original coordinates.

    We have proved that the $\SAut(X)$-orbit of every smooth point of $X$ meets $C_3$. Since the lifts from $Y_3\times\Aa^1$ connect any two smooth points of $C_3$, the group $\SAut(X)$ acts transitively on $X_{\mathrm{reg}}$. This completes the induction.
\end{proof}

\begin{cor}
    Suppose the initial trinomial variety $Y$ is non-rigid. Then the trinomial variety $X = Y \times \Aa^\theta$ is flexible for any $\theta > 0$.
\end{cor}

Combining Theorem~\ref{varietythm} with a recent result of R.~Isaev \cite[Proposition~4.5]{IsaevFiberProduct}, we obtain the following stronger corollary.

\begin{cor}
    Let $Y$ be a non-rigid initial trinomial variety and let $Z$ be a flexible affine variety. Then $Y\times Z$ is flexible.
\end{cor}

\end{document}